\ifdefined\pdfoutput\pdfoutput=1\relax\fi
\documentclass[11pt,a4paper,reqno]{amsart}
\usepackage[T1]{fontenc}
\usepackage{lmodern}
\usepackage{amsmath,amssymb}
\usepackage[expansion=false]{microtype}
\usepackage[a4paper,textwidth=150mm,textheight=240mm,centering,headheight=14pt,headsep=16pt]{geometry}
\usepackage[unicode,hidelinks]{hyperref}
\hypersetup{
  pdftitle={A sufficient condition for singular extremal solutions on a prescribed domain},
  pdfauthor={Yaqing Peng, Hongzhe Tao, and Wenming Zou},
  bookmarksdepth=2,
  pdfsubject={Brezis's problem on unbounded extremal solutions},
  pdfkeywords={extremal solutions, convex domains, Hardy inequality, semilinear Dirichlet problems}
}
\numberwithin{equation}{section}
\newtheorem{theorem}{Theorem}[section]
\newtheorem{proposition}[theorem]{Proposition}
\newtheorem{lemma}[theorem]{Lemma}
\newtheorem{corollary}[theorem]{Corollary}
\newcommand{\R}{\mathbb R}
\newcommand{\Sph}{\mathbb S}
\newcommand{\dS}{d\bar S}
\newcommand{\opD}{\mathcal D}
\newcommand{\calL}{\mathcal L}
\newcommand{\calF}{\mathcal F}
\newcommand{\Hdy}{\mathsf H_n}
\newcommand{\Id}{I}
\newcommand{\eps}{\varepsilon}
\newcommand{\tr}{\operatorname{tr}}
\newcommand{\sing}{\operatorname{Sing}}
\newcommand{\supp}{\operatorname{supp}}
\newcommand{\dif}{\,dx}
\newcommand{\doi}[1]{\href{https://doi.org/#1}{\nolinkurl{doi:#1}}}
\allowdisplaybreaks[1]
\begin{document}
\title[Singular extremal solutions on a prescribed domain]{A sufficient condition for\\singular extremal solutions on a prescribed domain}
\author{Yaqing Peng}
\author{Hongzhe Tao}
\author{Wenming Zou}
\address{Department of Mathematical Sciences, Tsinghua University,\newline
No.~1 Tsinghua Garden, Beijing 100084, People's Republic of China}
\email[Yaqing Peng]{\href{mailto:pyq23@mails.tsinghua.edu.cn}{pyq23@mails.tsinghua.edu.cn}}
\email[Hongzhe Tao]{\href{mailto:taohz25@mails.tsinghua.edu.cn}{taohz25@mails.tsinghua.edu.cn}}
\email[Wenming Zou]{\href{mailto:zou-wm@mail.tsinghua.edu.cn}{zou-wm@mail.tsinghua.edu.cn}}
\date{December 4, 2026}

\begin{abstract}
We prove that on every smooth bounded convex domain \(\Omega\subset\R^n\)
in dimension at least ten there is a smooth, positive, strictly increasing,
strictly convex and superlinear source \(F\) for the Dirichlet problem
\[
 -\Delta u=\lambda F(u)\quad\text{in }\Omega,\qquad
 u=0\quad\text{on }\partial\Omega .
\]
Its extremal parameter is one, and the extremal energy solution \(U\)
has a single interior singular point \(q\). For some positive constants
\(\kappa\) and \(\beta\) and a real constant \(c\),
\[
 \begin{gathered}
 U(x)=-\kappa\log|x-q|+c+O(|x-q|^\beta)\qquad(x\to q),\\
 \lim_{x\to q}|x-q|^2F'(U(x))=2(n-2).
 \end{gathered}
\]
On a general smooth bounded domain in these dimensions, the same
conclusion follows from a strictly stable positive Dirichlet solution
with a unique nondegenerate global maximum, for a smooth source whose
value and first two derivatives are positive. The singular
point can be placed in any neighborhood of the maximum, with agreement
of the two sources up to any prescribed level below its height.
Together with Dancer's thin-domain theorem, these results resolve
Brezis's Open Problem~6.1.
\end{abstract}
\maketitle

\section{Introduction}\label{sec:intro}
Let \(\Omega\subset\R^n\) be a bounded connected domain with
\(C^\infty\) boundary. Consider the semilinear Dirichlet problem
\begin{equation}\label{eq:P}
 -\Delta u=\lambda F(u)\quad\text{in }\Omega,\qquad
 u>0\quad\text{in }\Omega,\qquad u=0\quad\text{on }\partial\Omega .
\end{equation}
We take \(F:[0,\infty)\to(0,\infty)\) smooth, nondecreasing and convex,
with \(F(s)/s\to\infty\) as \(s\to\infty\). The extremal parameter and
extremal solution are defined by
\[
 \lambda^*(\Omega,F)=\sup\{\lambda>0:\eqref{eq:P}
     \text{ has a classical solution}\},\qquad
 u^*(\Omega,F)=\lim_{\lambda\uparrow\lambda^*(\Omega,F)}u_\lambda .
\]
Here \(0<\lambda^*<\infty\), and \(u_\lambda\) is the pointwise minimal
classical solution for \(0<\lambda<\lambda^*\). The branch is increasing
in \(\lambda\) and its limit is a weak solution at \(\lambda^*\)
\cite{Brezis}, \cite{BV}. Continuation and variational methods for such
positive branches were developed by Crandall and Rabinowitz \cite{CR}.
Martel proved uniqueness in the weak class at \(\lambda^*\) \cite{Martel}.

\subsection{The dimension threshold}
Joseph and Lundgren's work on positive sources \cite{JL} gives the
classical example on the unit ball. For \(n\ge3\) and \(F(s)=e^s\),
the function \(u_{\rm s}(x)=-2\log|x|\) is an unbounded weak energy
solution at \(\lambda=2(n-2)\). A weak energy solution belongs to
\(H^1_0(\Omega)\) and solves the equation in distributions.
Brezis and V\'azquez characterize the unbounded extremal energy
solutions by the semistability inequality \cite{BV}
\begin{equation}\label{eq:form-intro}
 Q_{\lambda,u}(\varphi):=
 \int_\Omega\big(|\nabla\varphi|^2-\lambda F'(u)\varphi^2\big)\dif\ge0
 \qquad(\varphi\in C_c^\infty(\Omega)).
\end{equation}
In the ball example, the potential is \(2(n-2)|x|^{-2}\).
The sharp Hardy inequality gives semistability exactly when
\[
 2(n-2)\le\frac{(n-2)^2}{4}
 \quad\Longleftrightarrow\quad n\ge10 .
\]
Thus \(u_{\rm s}\) is extremal in these dimensions, with equality of the
two coefficients in dimension ten.

For general positive convex sources, Nedev proved boundedness of the
extremal solution in dimensions two and three \cite{Nedev}.
Cabr\'e and Capella obtained boundedness through dimension nine for
semistable radial energy solutions on the ball \cite{CC}.
Cabr\'e proved the dimension-four result on convex domains \cite{Cabre},
and Villegas extended it to general smooth bounded domains \cite{Vil4}.
Cabr\'e, Figalli, Ros-Oton and Serra subsequently established
boundedness of the extremal solution through dimension nine on smooth
bounded domains for the full class of sources above \cite{CFRS}.

\subsection{Brezis's problem on convex domains}
Brezis and V\'azquez asked whether the singular behavior for the
exponential on the ball persists on smooth bounded convex domains
\cite{BV}. In his 2023 collection \cite{Brezis}, Brezis formulated
Open Problem~6.1 in two parts. In dimensions \(n\ge10\), is the
extremal solution for \(F(s)=e^s\) unbounded on every smooth bounded
convex domain? On a domain where it is bounded, can one choose an
admissible source whose extremal solution on that same domain is
unbounded?

Dancer's thin-domain theorem gives a negative answer to the first
question. Consider the ellipsoids
\begin{equation}\label{eq:ellip}
 E_a=\big\{(x',x_n)\in\R^{n-1}\times\R:
                  |x'|^2+a^{-2}x_n^2<1\big\},\qquad 0<a<1 .
\end{equation}
For each fixed \(n\ge10\), the exponential extremal solution on \(E_a\)
is bounded for sufficiently small \(a>0\) \cite{Dancer}, \cite{Davila}.
Near the ball, D\'avila and Dupaigne constructed singular solutions
for the exponential in dimensions \(n\ge4\), and identified them
with the extremal solution when \(n\ge11\) \cite{DD}.

Yu and Zhou addressed the second question on the thin ellipsoids
\eqref{eq:ellip} in sufficiently large dimensions \cite{YZ}. For each
such dimension and all sufficiently small \(a\), they choose
\(0<\delta_a\le C_n a^2\) in the quadratic family
\[
 f_\delta(s)=\frac{1+s+\delta(1+s)^2}{1+\delta}.
\]
The extremal solution on \(E_a\) for \(f_{\delta_a}\) is an unbounded
energy solution, with extremal parameter
\(\pi^2(1+\delta_a)/(4a^2)\).

Two related constructions prescribe the local form of a singular
solution. Mazzeo and Pacard constructed solutions with prescribed
interior singular sets for power nonlinearities \cite{MP}. Villegas
constructed radial singular extremal solutions on the ball by
prescribing the behavior of the linearized potential \cite{Vil}.
On a prescribed domain, producing an extremal solution requires
both extending the local singular profile to the boundary and proving
semistability throughout the domain.

\subsection{Main results}\label{sub:main}
We construct a source with a singular extremal solution on every smooth
bounded convex domain in dimension at least ten. The construction also
applies on a nonconvex domain when a strictly stable regular solution with
a unique nondegenerate maximum is available. It preserves the source on
a prescribed range below the maximum and locates the singularity near
the maximizing point.

Write \(\lambda_1(L)\) for the first Dirichlet eigenvalue of \(L\).
For a regular solution, strict stability means
\(\lambda_1(-\Delta-\lambda F'(u))>0\).
The set \(\sing(u)\) consists of the interior points at which \(u\)
is essentially unbounded in every neighborhood. For \(n\ge10\) put
\begin{equation}\label{eq:beta}
 m=n-2,\qquad c_n=2m,\qquad \Hdy=\frac{m^2}{4},\qquad
 \beta_n=\frac{\sqrt{m^2+16}-m}{2}.
\end{equation}

\begin{theorem}\label{th:main}
Let \(\Omega\subset\R^n\), \(n\ge10\). Suppose that
\(f_{\rm b}\in C^\infty(\R)\) satisfies
\(f_{\rm b}, f_{\rm b}', f_{\rm b}''>0\), and that
\(h_0\in C^\infty(\overline\Omega)\) is a positive solution of
\begin{equation}\label{eq:bgcriterion}
-\Delta h_0=f_{\rm b}(h_0),\qquad h_0|_{\partial\Omega}=0,\qquad
\lambda_1(-\Delta-f_{\rm b}'(h_0))>0 .
\end{equation}
Assume that \(h_0\) has a unique global maximum at \(p_0\), with
\(D^2h_0(p_0)\) negative definite. Put \(H_0=h_0(p_0)\).
Given \(0\le S<H_0\), a neighborhood \(\mathcal U\) of \(p_0\), and
\(0<\beta<\beta_n\), there are \(q\in\mathcal U\cap\Omega\) and
\(F\in C^\infty(\R)\) such that
\begin{gather}
 F>0,\quad F'>0,\quad F''>0,\quad
 \lim_{s\to+\infty}F(s)/s=+\infty,\label{eq:class}\\
 F(s)=f_{\rm b}(s)\quad(s\le S),\qquad
 \lambda^*(\Omega,F)=1 .\label{eq:agree}
\end{gather}
Its extremal solution \(U=u^*(\Omega,F)\) satisfies
\begin{gather}
 U\in H^1_0(\Omega)\cap C^\infty(\overline\Omega\setminus\{q\}),
 \qquad \sing(U)=\{q\},\label{eq:thsing}\\
 U(x)=-\kappa\log|x-q|+c+O(|x-q|^\beta),\qquad
 \lim_{x\to q}|x-q|^2 F'(U(x))=2(n-2)                         \label{eq:asym}
\end{gather}
for some \(\kappa>0\) and \(c\in\R\).
\end{theorem}

At the normalization \(\lambda^*=1\), the upper bound on \(S\) is
sharp. If \(F=f_{\rm b}\) on \([0,H_0]\), then \(h_0\) solves the
equation for \(F\) at \(\lambda=1\) with the same strictly stable
linearization. The Dirichlet implicit function theorem gives solutions
for \(\lambda>1\) close to one, and the maximum principle gives positivity.
Hence \(\lambda^*(\Omega,F)>1\).

Let the torsion function \(T_\Omega\) be the solution of
\[
 -\Delta T_\Omega=1\quad\text{in }\Omega,\qquad
 T_\Omega=0\quad\text{on }\partial\Omega .
\]
It is the first variation of the small positive branch of
\(-\Delta h=\mu e^h\), and a unique nondegenerate maximum of \(T_\Omega\)
gives the corresponding property for that branch.

\begin{corollary}\label{th:torsion}
Suppose \(n\ge10\) and \(T_\Omega\) has a unique global maximum at
\(x_T\) with negative definite Hessian. Given \(0<\beta<\beta_n\) and
a neighborhood \(\mathcal U\) of \(x_T\), there are \(q\in\mathcal U\cap\Omega\)
and a source satisfying \eqref{eq:class} for which \(\lambda^*=1\)
and \eqref{eq:thsing}--\eqref{eq:asym} hold.
This applies to every smooth bounded convex domain.
\end{corollary}

\begin{corollary}\label{th:samedomain}
Let \(n\ge10\). On every smooth bounded convex domain \(\Omega\) for
which \(u^*(\Omega,\exp)\) is bounded, there is an \(F\) satisfying
\eqref{eq:class} for which \(u^*(\Omega,F)\) has one logarithmic
singularity. For each fixed \(n\ge10\) and all sufficiently small \(a>0\), this holds on \(E_a\)
in \eqref{eq:ellip} with its singularity at the origin.
\end{corollary}

These corollaries give an affirmative answer to the second question
in Open Problem~6.1 on every domain in its stated class. Together with
Dancer's result for the exponential, this settles both parts.
The hypothesis of a regular solution with a unique nondegenerate
maximum has geometric content. For a concentric annulus, rotation
invariance makes all minimal solutions radial, so \(u^*\) is radial.
Its energy bound \cite{CFRS} places the radial profile in \(H^1(a,b)\)
for an annulus with radii \(0<a<b\), where the radial weight is bounded
below by \(a^{n-1}\). One-dimensional Sobolev embedding gives
\(u^*\in L^\infty(\Omega)\) on this domain.

\subsection{Proof outline}\label{sub:outline}
Starting from the strictly stable solution, we change the source near the
maximum value. If \(x_0\) is the maximizing point of the current solution
\(h\), its normalized Hessian is
\[
 P=-\frac{D^2h(x_0)}{f(h(x_0))},\qquad \tr P=1 .
\]
Successive changes make \(P\) close to \(I/n\) and preserve strict
stability and the prescribed low values of the source.

We then match an inner radial solution with a logarithmic singularity to
the exterior regular solution. A height parameter corrects the constant
part of the matching error, while a displacement of the center removes
its degree-one part. In the higher modes the weighted inverse is
controlled by the first positive exponent, which occurs in degree two.
At the Hardy threshold in dimension ten, a lower-order correction
produces a positive supersolution of the linearization on the inner
ball. We solve the exterior linearized equation with the trace of this
supersolution on the sphere. The radial derivative jump has the sign
required for a global supersolution. Semistability follows, and the
Brezis--V\'azquez criterion identifies the matched solution as extremal.

\subsection{Notation and organization}
Write \(B_r(q)=\{x\in\R^n:|x-q|<r\}\) and \(B_r=B_r(0)\).
We use \(\dS\) for probability measure on \(\Sph^{n-1}\), \(I\) for
the identity matrix and the operator norm for matrices. We fix a
H\"older exponent \(0<\alpha<1\). On matching spheres, \(\partial_r\)
points toward increasing radius on both sides.

Section~\ref{sec:background} prepares the regular solution.
Section~\ref{sec:inner} constructs the inner radial profile and inverts
the linear transmission operator. Section~\ref{sec:outer} treats the
exterior Dirichlet problem and its boundary derivatives.
Section~\ref{sec:proof} matches the solutions and proves semistability
and the main results.

\section{Preparing a regular solution}\label{sec:background}
Write \(L_h=-\Delta-f'(h)\) and
\[
  Q_h(\xi)=\int_\Omega\big(|\nabla\xi|^2-f'(h)\xi^2\big)\dif .
\]
Eigenvalues in this section refer to the Dirichlet realization.
For the rest of the construction a regular source is smooth, positive,
strictly increasing and strictly convex, with bounded derivatives of all
positive orders on \([-1,\infty)\).

\subsection{A change of the source near the maximum}
Starting with \eqref{eq:bgcriterion}, we may arrange bounded derivatives
above the peak. For a smooth cutoff \(0\le\chi\le1\) equal to one below
\(H_0+1\) and zero above \(H_0+2\), put
\[
 f_0''(s)=\chi(s)f_{\rm b}''(s)+(1-\chi(s))e^{-s}.
\]
Take \(f_0=f_{\rm b}\) below \(H_0+1\) and integrate twice above that
level, matching value and slope there. Then \(f_0\) is regular,
\(f_0(h_0)=f_{\rm b}(h_0)\), and \(f'_0(h_0)=f_{\rm b}'(h_0)\).

Fix \(g\in C^\infty(\R)\), nonnegative, nondecreasing and convex, with
\[
g=0\quad\text{on }(-\infty,-1],\qquad g(0)=1,\qquad
g''=0\quad\text{on }[0,\infty).
\]
For example, integrate a nonzero nonnegative \(C^\infty_c(-1,0)\)
function twice from \(-\infty\), and normalize its value at zero.

\begin{lemma}\label{le:step}
Let \(f\) be a regular source and \(h\in C^\infty(\overline\Omega)\) a
positive solution of \(-\Delta h=f(h)\) with zero boundary values.
Suppose \(\lambda_1(L_h)>0\) and \(h\) has a unique nondegenerate
global maximum \(x_0\).
Set
\[
H=h(x_0),\qquad b=f(H),\qquad P=-D^2h(x_0)/b .
\]
Suppose \(P\) belongs to a compact set \(\mathcal P\) of positive
definite trace-one matrices. There is \(\eta_0=\eta_0(n,g,\mathcal P)>0\)
such that for every \(0<\eta<\eta_0\) there is \(r_0=r_0(h,f,\eta)>0\)
with the following property. For each \(0<r<r_0\) there is a smooth
\(\widehat h\ge h\) with a unique nondegenerate maximum at \(\widehat x\). Set \(\widehat H=\widehat h(\widehat x)\) and
\begin{equation}\label{eq:fhat}
 \widehat f(s)=f(s)+\eta b\,g\left(\frac{s-\widehat H}{br^2}\right).
\end{equation}
Then \(-\Delta\widehat h=\widehat f(\widehat h)\) with zero boundary
values and \(\lambda_1(-\Delta-\widehat f'(\widehat h))>0\).
The matrix \(\widehat P=-D^2\widehat h(\widehat x)/\widehat f(\widehat H)\)
satisfies
\begin{align}
\widehat P&=\frac{P+\eta\mathcal A(P)}{1+\eta}+O_{\mathcal P}(\eta^2),\qquad|\widehat x-x_0|\le C_{\mathcal P}\eta r, \label{eq:update}\\
\mathcal A(P)&=\int_{\Sph^{n-1}}
\frac{(P^{1/2}\theta)\otimes(P^{1/2}\theta)}{\theta^TP\theta}\,\dS(\theta).
\label{eq:A}
\end{align}
\end{lemma}

\begin{proof}
Put \(M(w)=\max_{\overline\Omega}(h+w)\) and
\(N(w)=f(h+w)-f(h)-f'(h)w\). On the ball
\(\|w\|_\infty\le A\eta br^2\) in \(\{w\in C(\overline\Omega):w|_{\partial\Omega}=0\}\), define
\begin{equation}\label{eq:map}
 \mathcal T w=L_h^{-1}\!\left[N(w)+\eta b\,
       g\!\left(\frac{h+w-M(w)}{br^2}\right)\right].
\end{equation}
Near \(x_0\), \(h-H\le-c_{\mathcal P}b|x-x_0|^2\), and
\(H-h\) has a positive lower bound outside this neighborhood. Choose
\(K\) with \(c_{\mathcal P}K^2>4\). If \(2A\eta<1\), the added source
vanishes off \(B_{Kr}(x_0)\) for small \(r\).

Write \(\mathcal G=(-\Delta_D)^{-1}\) and \(I_r=\mathbf1_{B_{Kr}(x_0)}\).
Newtonian comparison gives \(0\le r^{-2}\mathcal G I_r\le C_nK^2\)
and \(r^{-2}\mathcal G I_r\to0\) off \(x_0\). For \(p>n/2\),
\(L_h^{-1}:L^p\to C^0\) is bounded. Dominated convergence in
\(L_h^{-1}I_r=\mathcal G I_r+L_h^{-1}(f'(h)\mathcal G I_r)\) gives
\begin{equation}\label{eq:green}
 \|L_h^{-1}I_r\|_\infty\le (C_nK^2+o(1))r^2 .
\end{equation}
Since \(|M(w)-M(\widetilde w)|\le\|w-\widetilde w\|_\infty\),
positivity of \(L_h^{-1}\) and Taylor's formula yield
\[
 \|\mathcal T0\|_\infty\le\eta b(C_nK^2+o(1))r^2,\qquad
 \operatorname{Lip}(\mathcal T)
 \le 2\eta\|g'\|_\infty(C_nK^2+o(1))+O_{h,f,A}(\eta br^2).
\]
Choose \(A>4(C_nK^2+1)\), then \(\eta\), then \(r\), so that the last
bound is at most \(1/2\). At the fixed point \(w\), convexity gives
\(N(w)\ge0\), hence \(w\ge0\). With \(\widehat h=h+w\) the threshold
\(M(w)=\widehat H\) is fixed, and elliptic regularity gives \(\widehat h\in C^\infty(\overline\Omega)\). The new source is regular since \(g'\) is bounded and \(g''\) has compact support.

In the variables \(x=x_0+ry\), set
\[
 W_r=\frac{w(x_0+ry)}{br^2},\qquad H_r=\frac{h(x_0+ry)-H}{br^2},
 \qquad c_r=\frac{M(w)-H}{br^2}.
\]
Then \(0\le W_r,c_r\le A\eta\), \(H_r\to-y^TPy/2\) locally in \(C^k\)
for each \(k\), and
\begin{equation}\label{eq:wscale}
 -\Delta W_r=r^2W_r\int_0^1 f'(h(x_0+ry)+tbr^2W_r)\,dt
                     +\eta g(H_r+W_r-c_r).
\end{equation}
Interior \(W^{2,p}\) estimates followed by Schauder estimates for
\eqref{eq:wscale} and its first derivatives give
\(\|W_r\|_{C^3(B_{2K})}\le C_{\mathcal P,K}\eta\). Derivatives of the
old source occur with \(r^2\), so \(r\) may be decreased for each
background. The height gap puts every maximizer in \(B_K\), where
\(D^2(H_r+W_r)\le-c_{\mathcal P}I\). Its unique maximizer \(y_r\)
satisfies \(|y_r|\le C_{\mathcal P}|\nabla W_r(0)|\le C_{\mathcal P}\eta\).

Along any locally convergent subsequence as \(r\downarrow0\), the limits
\(W,c\) satisfy
\[
 -\Delta W=\eta\rho,\qquad
 \rho=g(-y^TPy/2+W-c),\qquad \supp\rho\subset\overline B_K .
\]
The bounded harmonic function \(W-\eta\mathcal N\rho\) is constant,
where \(\mathcal N=(-\Delta)^{-1}\) is the Newtonian potential.
For \(\rho_P=g(-y^TPy/2)\), the local \(C^1\) bound and compact support
give \(\|\rho-\rho_P\|_{C^{0,\alpha}}\le C_{\mathcal P}\eta\).
Schauder's estimate for the potential therefore gives
\[
 -D^2W(0)=-\eta D^2\mathcal N\rho_P(0)+O_{\mathcal P}(\eta^2).
\]
In the Fourier multiplier \(\xi\otimes\xi/|\xi|^2\) of
\(-D^2\mathcal N\), substitute \(\xi=P^{1/2}\zeta\).
The radial integral is normalized by \(g(0)=1\), since
\(\rho_P(y)=g(-|P^{1/2}y|^2/2)\). The angular integral is
\(\mathcal A(P)\) in \eqref{eq:A}. Every subsequential limit has the
same error bound, and
\(\|D^2W_r(y_r)-D^2W_r(0)\|\le C_{\mathcal P}\eta |y_r|\).
Together with \(D^2H_r(y_r)\to-P\) and
\(\widehat f(M(w))/b\to1+\eta\), this proves \eqref{eq:update} for
\(r\) sufficiently small at fixed \(\eta\).

For stability write
\[
 \widehat f'(\widehat h)=f'(h)+o_{L^\infty}(1)+B_r,\qquad
 0\le B_r\le\eta K^2\|g'\|_\infty |x-x_0|^{-2}I_r .
\]
Choose \(\eta K^2\|g'\|_\infty\le\Hdy/2\). If stability fails along
\(r\downarrow0\), take tests with nonpositive form,
\(\|\nabla\xi_r\|_2=1\), \(\xi_r\rightharpoonup\xi\) in \(H^1_0\),
and \(\xi_r\to\xi\) in \(L^2\). Hardy's inequality gives
\(\int B_r\xi^2\to0\) and
\(\int B_r(\xi_r-\xi)^2\le\tfrac12\|\nabla(\xi_r-\xi)\|_2^2\).
Expanding the square and using Cauchy--Schwarz gives
\[
 0\ge\liminf_{r\downarrow0}
 \int_\Omega\!\big(|\nabla\xi_r|^2-\widehat f'(\widehat h)\xi_r^2\big)\dif
 \ge Q_h(\xi)+\tfrac12(1-\|\nabla\xi\|_2^2)>0 .
\]
The strict inequality uses \(\lambda_1(L_h)>0\) if \(\xi\ne0\).
\end{proof}

\subsection{The eigenvalues of the normalized Hessian}
\begin{proposition}\label{pr:round}
Starting from \((h_0,f_0)\) above, fix \(0\le S<H_0\).
For each \(\delta>0\) and \(d_0>0\) there is a regular source \(f\)
with a strictly stable solution \(h\) and a unique nondegenerate maximum
\(x_0\). They satisfy
\begin{equation}\label{eq:Pclose}
 |x_0-p_0|<d_0,\qquad
 \left\|\frac{-D^2h(x_0)}{f(h(x_0))}-\frac{\Id}{n}\right\|<\delta ,
\end{equation}
together with \(h\ge h_0\) and \(f=f_{\rm b}\) on \((-\infty,S]\).
\end{proposition}
\begin{proof}
In an eigenbasis of \(P\), write \(P=\operatorname{diag}(p_i)\) and
\(\mathcal A(P)=\operatorname{diag}(a_i)\), the latter by reflection.
The eigenvalues have the same order, as for the spatial sign covariance
matrix in \cite{DTV}.
For a quantitative bound put
\(A=\sum_kp_k\theta_k^2\), and let \(A'\) interchange
\(\theta_i,\theta_j\) in \(A\). Symmetrization gives
\begin{equation}\label{eq:ratio}
 \frac{a_i}{p_i}-\frac{a_j}{p_j}
 =\frac{p_j-p_i}{2}\int_{\Sph^{n-1}}
       \frac{(\theta_i^2-\theta_j^2)^2}{AA'}\,\dS .
\end{equation}
Put \(J(P)=\log(p_{\max}/p_{\min})\). If \(J(P)\ge\gamma>0\), then
\(AA'\le p_{\max}^2\) and
\(\int(\theta_i^2-\theta_j^2)^2\,\dS=4/[n(n+2)]\) for \(i\ne j\).
At the extreme indices \eqref{eq:ratio} yields
\[
 \frac{a_{\min}}{p_{\min}}-\frac{a_{\max}}{p_{\max}}
 \ge \frac{2(p_{\max}-p_{\min})}{n(n+2)p_{\max}^2}
 \ge c_\gamma:=\frac{2(1-e^{-\gamma})}{n(n+2)} .
\]
On \(J(P)\le J(P_0)+1\), \(P_0=-D^2h_0(p_0)/f_0(H_0)\),
the least eigenvalue is bounded away from zero. The leading matrix
in \eqref{eq:update} preserves eigenvalue order. Expanding its extreme
logarithms and using the operator-norm bound for eigenvalue perturbations
gives, also at multiple eigenvalues,
\[
 J(\widehat P)\le J(P)-c_\gamma\eta+C\eta^2 \quad (J(P)\ge\gamma).
\]
Choose \(\gamma\) so \(J(P)<\gamma\) implies
\(\|P-I/n\|<\delta\), then fix an admissible step
\(\eta\) with \(C\eta\le c_\gamma/2\). The decrease
\(c_\gamma\eta/2\) gives termination after finitely many steps.

At step \(j\) take \(r_j\) sufficiently small that
\[
 |x^{(j+1)}-x^{(j)}|<2^{-j-2}d_0,\qquad
 b_jr_j^2<H_0-S,\qquad b_j=f_j(H_j),\quad H_j=\max h_j .
\]
By Lemma~\ref{le:step}, \(h_{j+1}\ge h_j\) and
\(H_{j+1}-b_jr_j^2>S\). Thus \eqref{eq:fhat} preserves \(f_{\rm b}\)
on \((-\infty,S]\), and summing from \(x^{(0)}=p_0\) gives \(|x_0-p_0|<d_0\) for the final maximum.
\end{proof}

\section{A radial solution and its linearization}\label{sec:inner}

\subsection{The radial profile}
The logarithmic profile must join the quadratic part of the regular
background at large radius. We prescribe its linearized potential inside
a ball and set it equal to zero outside. Inverse constructions for
radial extremal solutions on the unit ball appear in
\cite{Vil}.

\begin{lemma}\label{le:model}
There exist a smooth nonnegative, nondecreasing, convex function
\(G:\R\to\R\), a smooth strictly decreasing \(v:(0,\infty)\to\R\) and
\(0<t_0<t_1\) such that
\begin{align}
-\Delta v&=1+G(v),&
0\le V(r):=G'(v(r))&\le c_n r^{-2},\label{eq:model}\\
v(r)&=-2\log r+c_* &&(0<r<t_0),\label{eq:modelin}\\
v(r)&=-r^2/(2n)+d_*r^{-m} &&(r>t_1).\label{eq:modelout}
\end{align}
With \(s_c=v(t_1)\), one has \(G(s)=0\) for \(s\le s_c\). For sufficiently large \(s\),
\(1+G(s)=c_ne^{s-c_*}\).
\end{lemma}
\begin{proof}
Take a smooth nonincreasing cutoff \(0\le\chi\le1\), equal to one on
\([0,1]\) and zero on \([2,\infty)\), and set \(V_0=c_n\chi/r^2\).
Continue \(Z=2/r\) from \(r=1\) by
\[
 Z''+\frac{n-1}{r}Z'+\left(V_0-\frac{n-1}{r^2}\right)Z=0.
\]
Writing \(Z=2a/r\) gives
\[
 (r^{n-3}a')'=r^{n-3}(c_n/r^2-V_0)a,\qquad a(1)=1,\quad a'(1)=0 .
\]
Integration up to any first zero gives \(a'\ge0\) and \(a\ge1\)
for \(r\ge1\). For \(r\ge2\), \(Z=Ar+Br^{1-n}\ge2/r\), hence \(A>0\).
With \(D=Z'+(n-1)Z/r\) we have \(D'=-V_0Z\le0\) and
\(D=nA=:c>0\) on \([2,\infty)\). Choose \(\widetilde v'=-Z\) and
\(v(r)=\widetilde v(r/\sqrt c)\), fixing the additive constant by
\eqref{eq:modelout}. This decreasing bijection onto \(\R\) defines \(G\) by
\[
 1+G(v(r))=c^{-1}D(r/\sqrt c)=-\Delta v(r),\qquad
 G'(v(r))=c^{-1}V_0(r/\sqrt c).
\]
Thus \(G\ge0\), \(G'\ge0\), and \(G''\ge0\) by monotonicity in \(r\).
Integrating \(v'\) at the two ends gives \eqref{eq:modelin} and
\eqref{eq:modelout} with \(t_0=\sqrt c\), \(t_1=2\sqrt c\).
For \(r<t_0\), \(1+G(v)=c_n/r^2=c_ne^{v-c_*}\).
\end{proof}

\subsection{The linear transmission problem}
For \(R>2t_1\) let \(D_\infty k\) be the increasing-radius derivative on
\(\partial B_R\) of the harmonic extension of \(k\) to \(\R^n\setminus B_R\)
which decays at infinity. On a spherical harmonic \(Y_j\) of degree \(j\),
\begin{equation}\label{eq:Dinf}
D_\infty Y_j=-\frac{j+m}{R}Y_j .
\end{equation}
For \(\nu\in\R\) define \(C^{k,\alpha}_\nu\) on
\(\overline B_R\setminus\{0\}\) by the norm
\[
\|u\|_{C^{k,\alpha}(\overline B_R\setminus B_{R/4})}
+\sup_{0<s\le R/4}s^{-\nu}
     \|u(s\,\cdot)\|_{C^{k,\alpha}(\overline B_2\setminus B_1)} .
\]
The weight applies to all spherical modes, including the constant mode
and the \(n\) degree-one modes.

\begin{proposition}\label{pr:inverse}
If \(0<\beta<\beta_n\), the operator
\begin{equation}\label{eq:lin}
\calL(\psi,\sigma,d)=
\big(-\Delta\psi-V\psi,\
 \partial_r\psi-D_\infty(\psi|_{\partial B_R}+\sigma)+d\cdot\theta\big),
\qquad \theta=y/|y|,
\end{equation}
is a bounded isomorphism from
\(C^{2,\alpha}_\beta\times\R\times\R^n\) onto
\(C^{0,\alpha}_{\beta-2}\times C^{1,\alpha}(\partial B_R)\).
\end{proposition}
\begin{proof}
First take \(V=c_n/r^2\) on \(B_R\). For
\(\nu_j=j(j+m)\), the degree-\(j\) spherical eigenvalue, the homogeneous
powers are
\begin{equation}\label{eq:indicial}
 \gamma_j^\pm=-m/2\pm a_j,\qquad a_j=\sqrt{\Hdy+\nu_j-c_n}.
\end{equation}
Both radial exponents are negative, with second solution \(r^{-4}\log r\)
at \(n=10\). The degree-one exponents are \(-1,1-m\), whereas
\(\gamma_2^+=\beta_n>\beta\). Thus the weight excludes all homogeneous
solutions in degrees zero and one.

For interior datum \(g_1\), set \(x=\log(R/r)\), \(z=r^{-\beta}\psi\),
\(f_1=r^{2-\beta}g_1\), and \(c_\beta=m/2+\beta\). Projection gives
\begin{equation}\label{eq:cylinder}
 -z_j''+2c_\beta z_j'+(a_j^2-c_\beta^2)z_j=(f_1)_j .
\end{equation}
For \(j=0,1\), \(c_\beta\pm a_j>0\). For each such \(b_0\), the
bounded inverse of \(\partial_x-b_0\) is
\[
 F\longmapsto-\int_x^\infty e^{-b_0(s-x)}F(s)\,ds .
\]
Factoring \eqref{eq:cylinder} and composing the two inverses determines
the low modes, including the double root. For \(j\ge2\) impose zero
trace at \(x=0\). The Green kernel is
\[
 K_j(x,s)=\frac{e^{c_\beta(x-s)}}{2a_j}
          \big(e^{-a_j|x-s|}-e^{-a_j(x+s)}\big),\qquad
 |K_j(x,s)|\le C e^{-(a_2-c_\beta)|x-s|}.
\]
As \(a_2>c_\beta\), spherical orthogonality and integration in \(s\) give
\[
 \sup_{x\ge0}\|z(x,\cdot)\|_{L^2(\Sph^{n-1})}\le C\|f_1\|_\infty .
\]
On unit strips \(W^{2,p}\) estimates and Sobolev embedding first bound
the supremum norm. Schauder estimates on smaller strips, with zero
high-mode trace at \(x=0\), then give
\(\|\psi\|_{C^{2,\alpha}_\beta}\le C\|g_1\|_{C^{0,\alpha}_{\beta-2}}\).
One may smooth the data by the spherical heat semigroup and pass to the
limit on compact strips with these uniform bounds.

For the remaining boundary datum in degrees \(j\ge2\), add
\((r/R)^{\gamma_j^+}\) times a trace coefficient. Its transmission
multiplier is
\begin{equation}\label{eq:mult}
 \frac{\gamma_j^++j+m}{R}
 =\frac{\sqrt{\Hdy+\nu_j-c_n}+\sqrt{\Hdy+\nu_j}}{R}.
\end{equation}
The sum of elliptic square roots on the right has order one and is
invertible on these modes. Its inverse has order \(-1\) and maps
\(C^{1,\alpha}\) to \(C^{2,\alpha}\) by the H\"older--Zygmund estimate
\cite{Taylor}. Finitely many low eigenvalues may be replaced by positive
ones when forming the square roots. For the homogeneous extension the
weighted \(L^2\) norm decays as \(e^{-(a_2-c_\beta)x}\), so the strip
estimates with the prescribed trace give the same weighted regularity.
Finally \(-D_\infty\sigma=m\sigma/R\) and \(d\cdot\theta\) supply the
mean and degree-one boundary mismatches. This inverts the pure model.

Multiplication by \(V-c_n/r^2\) is compact from \(C^{2,\alpha}_\beta\)
to \(C^{0,\alpha}_{\beta-2}\), since it vanishes near zero. Hence
\(\calL\) has index zero. In its kernel, \eqref{eq:indicial} and radial
ODE uniqueness force degrees zero and one to vanish, whence \(\sigma=d=0\).
Extend \(\psi\) by its decaying exterior harmonic extension. The matching
Cauchy data and \(\psi=O(r^\beta)\), \(\nabla\psi=O(r^{\beta-1})\)
give \(\psi\in\dot H^1(\R^n)\) and no flux term at zero. Integration by
parts and Hardy's inequality give
\[
 \Hdy\int_{\R^n}\frac{\psi^2}{r^2}\,dy
 \le \int_{\R^n}|\nabla\psi|^2\,dy
 =\int_{B_R}V\psi^2\,dy
 \le c_n\int_{B_R}\frac{\psi^2}{r^2}\,dy .
\]
As \(c_n\le\Hdy\), the extension vanishes outside \(B_R\).
Its zero Cauchy data give \(\psi=0\) in every interior mode.
\end{proof}

\section{The exterior Dirichlet problem}\label{sec:outer}
Fix \(R>2t_1\) and a regular background \(h,f\) as in
Proposition~\ref{pr:round}. Write \(H=h(x_0)\), \(b=f(H)\) and
\(P=-D^2h(x_0)/b\). For \(|z|\le\rho\le1\) and \(\ell>0\) set
\[
q_z=x_0+\ell z,\qquad
\Omega_{\ell,z}=\{y:q_z+\ell y\in\Omega\},\qquad
H_{\ell,z}(y)=\frac{h(q_z+\ell y)-h(q_z)}{b\ell^2}.
\]
For \(\ell\) small, \(B_{2R}\Subset\Omega_{\ell,z}\).
Taylor expansion about \(x_0\) shows, uniformly in \(z\) on fixed balls,
\begin{equation}\label{eq:Hlim}
H_{\ell,z}\longrightarrow H_{0,z}(y)
=-\tfrac12 y^TPy-(Pz)\cdot y \quad\text{in }C^{2,\alpha}.
\end{equation}
The subtraction of \(h(q_z)\) cancels the term that is constant in \(y\).

On \(\Omega\setminus\overline B_{\ell R}(q_z)\), solve
\(-\Delta U_{\rm out}=f(U_{\rm out})\) with zero boundary value on
\(\partial\Omega\). The inner boundary value is specified by writing
\begin{equation}\label{eq:out}
U_{\rm out}(q_z+\ell y)=h(q_z+\ell y)+b\ell^2w(y),\qquad
w|_{\partial B_R}=k .
\end{equation}
Write \(\opD_{\ell,z}(k)=\partial_rw|_{R+}\) and take boundary norms on \(\partial B_R\).

\begin{proposition}\label{pr:exterior}
On every fixed bounded ball of \(C^{2,\alpha}(\partial B_R)\) and for all
sufficiently small \(\ell\), \eqref{eq:out} has a solution close to \(h\)
which is unique in a fixed uniform neighborhood of \(h\). The map
\(\opD_{\ell,z}\) is differentiable in \(k\), continuous in \(z\), and
\begin{equation}\label{eq:DN}
\sup_{|z|\le\rho,\ k}
\left(\|\opD_{\ell,z}(k)-D_\infty k\|_{1,\alpha}
+\|\opD_{\ell,z}'(k)-D_\infty\|_{C^{2,\alpha}\to C^{1,\alpha}}\right)
\longrightarrow0 .
\end{equation}
\end{proposition}

\begin{proof}
Fix \(0<\zeta<\lambda_1(L_h)\) and solve
\((L_h-\zeta)\Phi=1\) with zero boundary values. Then \(\Phi\ge0\).
For \(p=m-1\), \(t=|x-q_z|\), put
\[
 K_{\ell,z}(x)=(\ell R)^p(t^{-p}+C_h\Phi(x)),\qquad
 (L_h-\zeta)t^{-p}=t^{-p}\big(pt^{-2}-f'(h)-\zeta\big).
\]
The last expression is nonnegative near \(q_z\) and bounded below away
from it. Choose \(C_h\) uniformly for \(|z|\le\rho\). Then
\((L_h-\zeta)K_{\ell,z}\ge0\), \(K_{\ell,z}|_{t=\ell R}\ge1\), and
\begin{equation}\label{eq:barouter}
 0\le K_{\ell,z}(q_z+\ell y)\le(R/|y|)^p+C_{h,R}\ell^p .
\end{equation}
On a fixed uniform neighborhood of \(h\) every secant slope of \(f\) is
at most \(f'(h)+\zeta\). Domain monotonicity gives
\(\lambda_1(L_h-\zeta;\Omega\setminus\overline B_{\ell R}(q_z))>0\).
Thus \(h\pm b\ell^2\|k\|_\infty K_{\ell,z}\) are ordered barriers for
small \(\ell\). Iteration and the maximum principle give existence
between them and uniqueness in that neighborhood.

For fixed \(\ell,z\) the invertible Dirichlet linearization gives
differentiability in \(k\). Write \(\dot w\) for the derivative in
direction \(\dot k\), and \(h_y=h(q_z+\ell y)\). On the rescaled exterior,
\[
 \begin{aligned}
 -\Delta w&=\ell^2 a w,& a&=\int_0^1 f'(h_y+t b\ell^2 w)\,dt,\\
 -\Delta\dot w&=\ell^2 f'(U_{\rm out}(q_z+\ell y))\dot w,&
 |\dot w|&\le\|\dot k\|_\infty K_{\ell,z}(q_z+\ell y).
 \end{aligned}
\]
Use \(u=w,\dot w\) with respective traces \(k_u=k,\dot k\), and let
\(E k_u\) be the decaying harmonic extension. Fix \(J>3R\).
Then \(B_J\subset\Omega_{\ell,z}\) uniformly in \(z\) for small \(\ell\).
On \(R<|y|<J\) the difference \(u-E k_u\) has zero inner trace. At \(J\)
its size is at most \(C_{h,R}\|k_u\|_\infty(J^{-p}+\ell^p)\), by
\eqref{eq:barouter} and \(|E k_u|\le\|k_u\|_\infty(R/|y|)^m\).
Its Laplacian is \(O_{h,R}(\ell^2\|k_u\|_\infty)\). Comparison with
the annular Poisson solution and boundary Schauder estimates on a fixed
inner collar give
\[
 \|\partial_r(u-E k_u)|_{R}\|_{1,\alpha}
 \le \big[C_{h,R}J^{-p}+C_{h,R,J}(\ell^p+\ell^2)\big]
       \|k_u\|_{2,\alpha}.
\]
Indeed, on that collar boundary \(W^{2,p'}\) estimates with
\(p'>n/(1-\alpha)\) bound the \(C^{0,\alpha}\) norm of the rescaled
right-hand side by \(C_{h,R}\ell^2\|k_u\|_{2,\alpha}\), uniformly on
the given trace ball. Letting \(\ell\downarrow0\), then \(J\to\infty\),
proves \eqref{eq:DN}. For fixed \(\ell\), identify nearby punctures by
diffeomorphisms which translate the inner sphere and fix the outer
boundary. The same Dirichlet implicit function theorem gives continuity in
\(z\).
\end{proof}

\section{Proofs of the main results}\label{sec:proof}

\subsection{Matching at a moving center}
Fix \(0<\beta<\beta_n\) and the model from Lemma~\ref{le:model}. Choose \(R\) so that
\begin{equation}\label{eq:Rchoice}
R>\max\{2t_1,2\},\qquad |d_*|R^{-m}<\tfrac14,\qquad
-R^2/(16n)+4<s_c .
\end{equation}
The desired tolerance on \(\|P-I/n\|\) will depend only on these model
data. The final small length \(\ell\) may depend on the background which
realizes this tolerance.

\begin{proposition}\label{pr:match}
For every sufficiently small \(e>0\) there is \(\delta>0\) with the
following property. Suppose the regular background in
Proposition~\ref{pr:round} satisfies \(\|P-I/n\|<\delta\).
For every sufficiently small \(\ell>0\) there are \(z_\ell=o(1)\),
\(\sigma\in\R\) and \(\psi\in C^{2,\alpha}_\beta\), with
\(\|\psi\|_{C^{2,\alpha}_\beta}+|\sigma|< e\), such that, for
\(q=x_0+\ell z_\ell\), the scalar source
\begin{equation}\label{eq:F}
\tau=h(q)+b\ell^2\sigma,\qquad
F(s)=f(s)+bG\left(\frac{s-\tau}{b\ell^2}\right)
\end{equation}
admits a solution of \(-\Delta U=F(U)\) on \(\Omega\setminus\{q\}\) with
zero Dirichlet data. In the inner ball the solution is
\begin{equation}\label{eq:Uin}
U(q+\ell y)=h(q)+b\ell^2\big(\sigma+v(|y|)+\psi(y)\big),\qquad
0<|y|\le R .
\end{equation}
On the exterior it is the regular solution \eqref{eq:out}.
\end{proposition}

\begin{proof}
For \(|z|\le\rho\) equality of the two traces at \(|y|=R\) fixes
\begin{equation}\label{eq:trace}
 k=\sigma+v(R)+\psi|_{\partial B_R}-H_{\ell,z}|_{\partial B_R}.
\end{equation}
Allow a degree-one error \(d\cdot\theta\) in the derivative. For
\(X=(\psi,\sigma,d)\), the two components of \(\calF_{\ell,z}(X)\) are
\begin{align}
 &-\Delta\psi-\big(G(v+\psi)-G(v)\big)
 -\left(\frac{f(h(q_z)+b\ell^2(\sigma+v+\psi))}{b}-1\right),
                                                     \label{eq:Fin}\\
 &\partial_r(v+\psi)-\partial_rH_{\ell,z}
                  -\opD_{\ell,z}(k)+d\cdot\theta
                  \quad\text{on }\partial B_R .     \label{eq:Fbd}
\end{align}
At \(\ell=0\) omit the last parentheses in \eqref{eq:Fin} and use
\(H_{0,z},D_\infty\) in the boundary equation. For \(P=I/n,\ z=0\),
\(X=0\) solves the limit since \(v+r^2/(2n)=d_*r^{-m}\) for \(r\ge R\).
For any \(P,z\), \(D_X\calF_{0,z}(0)=\calL\). The trace-free quadratic
and linear parts in \eqref{eq:Hlim} have spherical degrees two and one.
By \eqref{eq:Dinf}, \((\partial_r-D_\infty)(r^jY_j)|_R=(2j+m)R^{j-1}Y_j\),
where \(D_\infty\) acts on the trace. Hence
\begin{align}
 \calF_{0,z}(0)&=\left(0,\tfrac{R(n+2)}2\,\theta^T(P-I/n)\theta
                                +n(Pz)\cdot\theta\right),\label{eq:res}\\
 \calF_{0,z}(X)&=\calF_{0,0}(X)+(0,n(Pz)\cdot\theta).  \label{eq:additive}
\end{align}

Use the product norms of Proposition~\ref{pr:inverse}. For
\(\|X\|\le e\), near zero the nonlinear remainder is
\(G(v+\psi)-G(v)-V\psi=c_n r^{-2}(e^\psi-1-\psi)\).
On an annulus of radius \(s\),
\(\|\psi(s\,\cdot)\|_{2,\alpha}\le e s^\beta\). The product estimate
there and smooth composition on the complementary annulus bound the
remainder in \(C^{0,\alpha}_{\beta-2}\) by \(C_Re^2\) and its derivative
by \(C_Re\). For the regular term, \(h(q_z)-H=O_h(\ell^2|z|^2)\) and
\[
 \left|\frac{f(h(q_z)+b\ell^2(\sigma+v+\psi))}{b}-1\right|
 \le C_{h,f,R}\ell^2(1+|\log r|).
\]
Here \(f'\) and \(f''\) are bounded on \([-1,\infty)\), which contains
all the arguments for small \(\ell\) since \(v\ge v(R)\).
On rescaled small annuli \(v(s\,\cdot)+2\log s\) has bounded
\(C^{0,\alpha}\) norm. Since \(s^{2-\beta}(1+|\log s|)\) stays bounded,
the regular term and its \(X\)-derivative are \(O_{h,f,R}(\ell^2)\) in
the respective weighted norms.

Together with \eqref{eq:Hlim} and \eqref{eq:DN} this gives
\begin{align}
 \sup_{\|X\|\le e,\,|z|\le\rho}
 \|D_X\calF_{\ell,z}(X)-\calL\|&\le C_Re+o_{h,f}(1), \label{eq:der}\\
 \sup_{|z|\le\rho}\|\calF_{\ell,z}(0)\|
 &\le C_R(\|P-I/n\|+\rho)+o_{h,f}(1).                \label{eq:val}
\end{align}
Write \(M=\|\calL^{-1}\|\). Choose \(C_ReM<1/4\), then
\(C_R(\delta+\rho)M<e/8\), and finally \(\ell\) small for the chosen
background. The maps \(X\mapsto X-\calL^{-1}\calF_{\ell,z}(X)\)
are \(1/2\)-contractions of the closed \(e\)-ball, also for \(\ell=0\).
Their fixed points \(X_{\ell,z}\) depend continuously on \(z\).
The traces in \eqref{eq:trace} lie in a fixed \(C^{2,\alpha}\) ball.
Thus \eqref{eq:Hlim}, \eqref{eq:DN} and the regular-term bound give
\begin{equation}\label{eq:uniform}
 \sup_{|z|\le\rho}\|X_{\ell,z}-X_{0,z}\|
 \le 2M\sup_{|z|\le\rho,\,\|X\|\le e}
       \|\calF_{\ell,z}(X)-\calF_{0,z}(X)\|\longrightarrow0 .
\end{equation}

At \(z=0\), reflection and uniqueness make \(\psi_{0,0}\) even and
\(d_{0,0}=0\). The contraction bound gives
\(\|X_{0,0}\|\le2M\|\calF_{0,0}(0)\|\le2MC_R\delta<e/4\).
With \(n\|P\|\rho<e/4\), \eqref{eq:additive} and uniqueness give
\(X_{0,z}=(\psi_{0,0},\sigma_{0,0},-nPz)\). Hence
\[
 \sup_{|z|\le\rho}|d_{\ell,z}+nPz|\to0,\qquad
 z\longmapsto(nP)^{-1}(d_{\ell,z}+nPz)
\]
defines a continuous self-map of \(\overline B_\rho\) for small \(\ell\).
At a Brouwer fixed point \(z_\ell\) we have \(d_{\ell,z_\ell}=0\) and
\(|z_\ell|\le\|(nP)^{-1}\|\sup_z|d_{\ell,z}+nPz|\to0\).

It remains to check the exterior source. By \eqref{eq:trace} and
\eqref{eq:modelout},
\(\|k\|_\infty\le |d_*|R^{-m}+C_R(e+\delta+\rho)+o_{h,f}(1)<1\),
so \(\|w\|_\infty\le2\) by \eqref{eq:barouter}. For \(\delta\) small,
\(\lambda_{\min}(P)>3/(4n)\). In a fixed neighborhood of \(x_0\),
\[
 h(x)\le H-\frac b{4n}|x-x_0|^2,\qquad
 H_{\ell,z}(y)\le-\frac{|y|^2}{16n}+C_n\rho^2\quad(|y|\ge R),
\]
using \(h(q_z)\ge H-C_n b\ell^2|z|^2\) and
\(|y+z|\ge |y|/2\). Outside this neighborhood the fixed height gap
makes \(H_{\ell,z}\to-\infty\) uniformly. Taking \(C_n\rho^2<1\) and
\(e<1\), \eqref{eq:Rchoice} gives \(H_{\ell,z_\ell}+w-\sigma<s_c\)
on the exterior. There \(G=G'=0\) at the argument in \eqref{eq:F}.
Equality of the two Cauchy data now gives a weak solution across the
sphere, smooth on \(\overline\Omega\setminus\{q\}\) by elliptic regularity.
\end{proof}

\subsection{Semistability at the Hardy threshold}
\begin{proof}[Proof of Theorem~\ref{th:main}]
Choose \(d_0>0\) with \(B_{2d_0}(p_0)\subset\Omega\cap\mathcal U\).
Use Proposition~\ref{pr:round} with this \(d_0\) and the tolerance
required in Proposition~\ref{pr:match}. Since \(q=x_0+\ell z_\ell\),
\(q\in\mathcal U\) for small \(\ell\). Write \(r=|y|\),
\(\eps=\|\psi\|_{C^{2,\alpha}_\beta}\) and \(M_f=\sup_{s\ge-1}|f'(s)|\).
Near zero \(G'(v+\psi)=c_n r^{-2}e^\psi\). On the complementary
annulus \(G'\) is Lipschitz on the range of \(v+\psi\). By \eqref{eq:model},
\begin{equation}\label{eq:pot}
 \ell^2F'(U(q+\ell y))=\ell^2 f'(U(q+\ell y))+G'(v+\psi)
 \le\Hdy r^{-2}+C_R\eps r^{\beta-2}+M_f\ell^2 .
\end{equation}
Choose \(A\beta^2\ge C_R,\ 4B\ge1\), and set
\begin{equation}\label{eq:Y}
 Y_{\rm in}(r)=r^{-m/2}(1-A\eps r^\beta-BM_f\ell^2r^2).
\end{equation}
Since \((-\Delta-\Hdy/r^2)(-r^{-m/2+\gamma})
=\gamma^2r^{-m/2+\gamma-2}\), taking \(e\) small before preparing
the background, then taking \(\ell\) small, gives \(0<Y_{\rm in}\le r^{-m/2}\) and
\[
 (-\Delta_y-\ell^2F'(U(q+\ell y)))Y_{\rm in}\ge0 .
\]
The same choices ensure
\begin{equation}\label{eq:inslope}
 \frac{R Y_{\rm in}'(R)}{Y_{\rm in}(R)}
 =-\frac m2-
 \frac{A\beta\eps R^\beta+2BM_f\ell^2R^2}
      {1-A\eps R^\beta-BM_f\ell^2R^2}\ge-\frac m2-1 .
\end{equation}

On the physical exterior solve \((-\Delta-f'(U_{\rm out}))Y_{\rm out}=0\)
with inner value \(Y_{\rm in}(R)\) and outer value zero. Strict
stability of \(h\) and \(\|U_{\rm out}-h\|_\infty=O_{h,f}(\ell^2)\)
give \(Y_{\rm out}>0\). Its rescaling is \(Y_{\rm in}(R)\) times the
linearized exterior extension of the constant trace \(1\). Thus
\eqref{eq:DN} and \eqref{eq:Dinf} give, uniformly in \(\theta\),
\begin{equation}\label{eq:outslope}
 \frac{R\,\partial_r[Y_{\rm out}(q+\ell r\theta)]_{r=R}}{Y_{\rm in}(R)}
 =R\opD'_{\ell,z_\ell}(k)[1]=-m+o_{h,f}(1)\le-m+1 .
\end{equation}
Glue \(Y_{\rm in}(|x-q|/\ell)\) to \(Y_{\rm out}\). The surface
coefficient in \(-\Delta Y\) is the inner minus the outer radial
derivative, both in physical coordinates. By \eqref{eq:inslope} and
\eqref{eq:outslope} it is at least \((m/2-2)Y_{\rm in}(R)/(\ell R)>0\).
This also covers \(n=10\), where \(c_n=\Hdy=16\).

Testing the resulting supersolution with \(\varphi^2/Y\) for
\(\varphi\in C_c^\infty(\Omega\setminus\{q\})\) gives
\[
 \int_\Omega F'(U)\varphi^2\dif
 \le\int_\Omega\nabla Y\cdot\nabla(\varphi^2/Y)\dif
 =\int_\Omega\big(|\nabla\varphi|^2-
       |\nabla\varphi-\varphi\nabla Y/Y|^2\big)\dif .
\]
A cutoff equal to zero on \(B_t(q)\), one off \(B_{2t}(q)\), with
gradient bounded by \(C/t\), costs \(O(t^{n-2})\) in Dirichlet energy.
Density and Fatou's lemma therefore give
\begin{equation}\label{eq:stable}
 \int_\Omega F'(U)\varphi^2\dif\le\int_\Omega|\nabla\varphi|^2\dif
 \qquad(\varphi\in H^1_0(\Omega)).
\end{equation}

For \(t=|x-q|\), \eqref{eq:modelin} and \eqref{eq:Uin} yield
\[
 \begin{aligned}
 U(x)&=-2b\ell^2\log t+c+O(t^\beta),&
 |\nabla U(x)|&=O(t^{-1}),\\
 F(U(x))&=O(t^{-2}+1+|\log t|),&
 t^2F'(U(x))&\longrightarrow c_n .
 \end{aligned}
\]
Consequently \(U\in H^1_0(\Omega)\), \(F(U)\in L^2(\Omega)\), and
\(UF(U)\in L^1(\Omega)\). Integration by parts off \(B_t(q)\) leaves
a flux \(O(t^{n-2})\) against smooth tests. Thus \(-\Delta U=F(U)\)
weakly in \(\Omega\), also against \(H^1_0\) tests by density. The
maximum principle on the punctured domains gives \(U>0\), since
\(F>0\) and \(U\to\infty\) at \(q\).

After \(J\) preparation steps, \(H_j=\max h_j\), \(b_j=f_j(H_j)\),
and \(\tau=h_J(q)+b_J\ell^2\sigma\). The full scalar source is
\begin{equation}\label{eq:explicit}
 F(s)=f_0(s)+\sum_{j=0}^{J-1}\eta b_j
       g\!\left(\frac{s-H_{j+1}}{b_jr_j^2}\right)
      +b_JG\!\left(\frac{s-\tau}{b_J\ell^2}\right).
\end{equation}
The additions in \eqref{eq:explicit} are nonnegative, nondecreasing and
convex, so \(F^{(k)}\ge f_0^{(k)}>0\) for \(k=0,1,2\). The bounded
slope of \(f_J\) and Lemma~\ref{le:model} give, as \(s\to+\infty\),
\[
 F(s)=A_\ell e^{s/(b_J\ell^2)}+O(1+s),\qquad
 A_\ell=b_Jc_n\exp\!\left(-c_*-\frac{\tau}{b_J\ell^2}\right)>0 .
\]
By Proposition~\ref{pr:round}, \(f_J=f_{\rm b}\) on \((-\infty,S]\).
The last term in \eqref{eq:explicit} vanishes up to \(s_\ell=\tau+b_J\ell^2s_c\),
and \(s_\ell\to H_J\ge H_0>S\).
This proves the source and agreement conditions. The positive unbounded
weak energy solution \(U\) satisfies \eqref{eq:stable}, so
\cite{BV} gives \(\lambda^*=1\) and \(U=u^*(\Omega,F)\).
Its expansion and smoothness off \(q\) give \eqref{eq:thsing}--\eqref{eq:asym}.
\end{proof}

\begin{proof}[Proof of Corollary~\ref{th:torsion}]
The Dirichlet implicit function theorem at \((\mu,h)=(0,0)\) gives a
smooth branch \(-\Delta h_\mu=\mu e^{h_\mu}\), \(h_\mu|_{\partial\Omega}=0\).
Differentiating at zero yields
\[
 h_\mu=\mu T_\Omega+O(\mu^2)\ \text{in }C^{2,\alpha}(\overline\Omega),
 \qquad
 \lambda_1(-\Delta-\mu e^{h_\mu})
 \ge\lambda_1(-\Delta)-\mu e^{\|h_\mu\|_\infty}>0
\]
for small \(\mu>0\). The maximum principle gives \(h_\mu>0\).
Choose a ball about \(x_T\) on which \(D^2T_\Omega\le-cI\), \(c>0\).
For small \(\mu\), \(D^2(h_\mu/\mu)\le-cI/2\) there, and the strict
height gap off the ball persists. The unique nondegenerate maximum
of \(h_\mu\) therefore tends to \(x_T\). Apply Theorem~\ref{th:main}
with \(f_{\rm b}(s)=\mu e^s\) and a neighborhood contained in
\(\mathcal U\). For \(0\le S<\max h_\mu\), the rescaled source
\(F/\mu=e^s\) on \((-\infty,S]\) has the same extremal solution at
parameter \(\mu\).

On a convex domain \(w=-\sqrt{T_\Omega}\) is convex by power concavity
\cite{Ken}, and
\[
 \Delta w=\frac{1+2|\nabla w|^2}{-2w},\qquad w<0 .
\]
At fixed gradient the reciprocal right-hand side is affine in \(w\).
The constant-rank theorem \cite{KL} applies to \(D^2w\).
For all small \(p\), \(w-p\cdot x\) attains its minimum in the interior,
so \(\nabla w(\Omega)\) contains a ball. Sard's theorem gives full rank
somewhere and hence everywhere. At the unique minimum of \(w\),
\(D^2T_\Omega=2wD^2w<0\), as in \cite{HLP}.
\end{proof}

\begin{proof}[Proof of Corollary~\ref{th:samedomain}]
Apply Corollary~\ref{th:torsion} on the prescribed convex domain.
On \(E_a\), Dancer's thin-domain result gives a bounded exponential
extremal solution for small \(a\)
\cite{Dancer}, \cite{Davila}. Here
\[
 T_{E_a}(x)=\frac{1-|x'|^2-a^{-2}x_n^2}{2(n-1+a^{-2})}.
\]
Uniqueness on the regular branch and in \eqref{eq:map} preserves
reflection through the origin, so every regular maximum is at zero.
At \(z=0\) the finite-\(\ell\) equations
\eqref{eq:Fin}--\eqref{eq:Fbd} are invariant under
\((\psi(y),\sigma,d)\mapsto(\psi(-y),\sigma,-d)\).
Uniqueness of the small solution gives \(d=-d=0\), hence \(q=0\).
\end{proof}

\section*{Acknowledgements}
\begingroup
\setlength{\rightskip}{0pt plus 1fil}
Wenming Zou is supported by National Key R\&D Program of China
(Grant~2023YFA1010001) and National Natural Science Foundation of China
\mbox{(No.~12571123 and No.~12671139)}.
\par
\endgroup

\section*{Data Availability}
No data was used for the research described in this paper.

\section*{Statements and Declarations}
\noindent\textbf{Conflict of interest.}
On behalf of all authors, the corresponding author states that there
is no conflict of interest.

\noindent\textbf{AI usage statement.}
The authors used ChatGPT during research discussions and
manuscript preparation. It helped locate relevant literature, verify
references, and check mathematical arguments. It also
assisted with language editing and \LaTeX{} typesetting. The authors carefully reviewed the AI-generated materials, and independently wrote and revised the manuscript. The authors
take full responsibility for the validity, accuracy, and integrity of
the mathematical proofs in this paper.


\begin{thebibliography}{99}
\bibitem{Brezis}
H. Brezis, Some of my favorite open problems.
\emph{Rend. Lincei Mat. Appl.} \textbf{34} (2023), no.~2, 307--335.
\doi{10.4171/RLM/1008}.

\bibitem{BV}
H. Brezis and J.~L. V\'azquez, Blow-up solutions of some nonlinear
elliptic problems. \emph{Rev. Mat. Univ. Complut. Madrid} \textbf{10}
(1997), no.~2, 443--469.
\doi{10.5209/rev_REMA.1997.v10.n2.17459}.

\bibitem{Cabre}
X. Cabr\'e, Regularity of minimizers of semilinear elliptic problems up
to dimension \(4\). \emph{Comm. Pure Appl. Math.} \textbf{63} (2010),
no.~10, 1362--1380. \doi{10.1002/cpa.20327}.

\bibitem{CC}
X. Cabr\'e and A. Capella, Regularity of radial minimizers and extremal
solutions of semilinear elliptic equations. \emph{J. Funct. Anal.}
\textbf{238} (2006), no.~2, 709--733. \doi{10.1016/j.jfa.2005.12.018}.

\bibitem{CFRS}
X. Cabr\'e, A. Figalli, X. Ros-Oton and J. Serra, Stable solutions to
semilinear elliptic equations are smooth up to dimension 9.
\emph{Acta Math.} \textbf{224} (2020), no.~2, 187--252.
\doi{10.4310/ACTA.2020.v224.n2.a1}.

\bibitem{CR}
M.~G. Crandall and P.~H. Rabinowitz, Some continuation and variational
methods for positive solutions of nonlinear elliptic eigenvalue problems.
\emph{Arch. Rational Mech. Anal.} \textbf{58} (1975), no.~3, 207--218.
\doi{10.1007/BF00280741}.

\bibitem{Dancer}
E.~N. Dancer, \emph{Weakly nonlinear Dirichlet problems on long or thin domains}.
Mem. Amer. Math. Soc. \textbf{105} (1993), no.~501.
\doi{10.1090/memo/0501}.

\bibitem{Davila}
J. D\'avila, Singular solutions of semi-linear elliptic problems.
In \emph{Handbook of Differential Equations: Stationary Partial
Differential Equations}, vol.~VI, Elsevier/North-Holland, Amsterdam,
2008, 83--176. \doi{10.1016/S1874-5733(08)80019-8}.

\bibitem{DD}
J. D\'avila and L. Dupaigne, Perturbing singular solutions of the Gelfand
problem. \emph{Commun. Contemp. Math.} \textbf{9} (2007), no.~5, 639--680.
\doi{10.1142/S0219199707002575}.

\bibitem{DTV}
A. D\"urre, D.~E. Tyler and D. Vogel, On the eigenvalues of the spatial
sign covariance matrix in more than two dimensions.
\emph{Statist. Probab. Lett.} \textbf{111} (2016), 80--85.
\doi{10.1016/j.spl.2016.01.009}.

\bibitem{HLP}
A. Henrot, I. Lucardesi and G. Philippin, On two functionals involving
the maximum of the torsion function.
\emph{ESAIM Control Optim. Calc. Var.} \textbf{24} (2018), no.~4,
1585--1604. \doi{10.1051/cocv/2017069}.

\bibitem{JL}
D.~D. Joseph and T.~S. Lundgren, Quasilinear Dirichlet problems driven by
positive sources. \emph{Arch. Rational Mech. Anal.} \textbf{49} (1973),
241--269. \doi{10.1007/BF00250508}.

\bibitem{Ken}
A.~U. Kennington, Power concavity and boundary value problems.
\emph{Indiana Univ. Math. J.} \textbf{34} (1985), no.~3, 687--704.
\doi{10.1512/iumj.1985.34.34036}.

\bibitem{KL}
N.~J. Korevaar and J.~L. Lewis, Convex solutions of certain elliptic
equations have constant rank Hessians.
\emph{Arch. Rational Mech. Anal.} \textbf{97} (1987), 19--32.
\doi{10.1007/BF00279844}.

\bibitem{Martel}
Y. Martel, Uniqueness of weak extremal solutions of nonlinear elliptic
problems. \emph{Houston J. Math.} \textbf{23} (1997), no.~1, 161--168.

\bibitem{MP}
R. Mazzeo and F. Pacard, A construction of singular solutions for a
semilinear elliptic equation using asymptotic analysis.
\emph{J. Differential Geom.} \textbf{44} (1996), no.~2, 331--370.
\doi{10.4310/jdg/1214458975}.

\bibitem{Nedev}
G. Nedev, Regularity of the extremal solution of semilinear elliptic
equations. \emph{C. R. Acad. Sci. Paris S\'er. I Math.}
\textbf{330} (2000), no.~11, 997--1002.
\doi{10.1016/S0764-4442(00)00289-5}.

\bibitem{Taylor}
M.~E. Taylor, \emph{Partial Differential Equations II. Qualitative Studies
of Linear Equations}, second ed., Applied Mathematical Sciences, vol.~116,
Springer, New York, 2011. \doi{10.1007/978-1-4419-7052-7}.

\bibitem{Vil4}
S. Villegas, Boundedness of extremal solutions in dimension \(4\).
\emph{Adv. Math.} \textbf{235} (2013), 126--133.
\doi{10.1016/j.aim.2012.11.015}.

\bibitem{Vil}
S. Villegas, Behavior near the origin of \(f'(u^*)\) in radial singular
extremal solutions. \emph{J. Differential Equations} \textbf{270}
(2021), 947--960. \doi{10.1016/j.jde.2020.09.007}.

\bibitem{YZ}
B. Yu and Y. Zhou, Singular extremal solutions on thin ellipsoids with
varying nonlinearities. Preprint, 2026.
\href{https://arxiv.org/abs/2609.06673}{arXiv:2609.06673} [math.AP].
\end{thebibliography}
\end{document}